\documentclass{amsart}

\usepackage{amsmath, amssymb, amsthm}
\usepackage{mathrsfs}
\usepackage{xcolor}
\usepackage{graphicx}
\usepackage[margin=2cm]{geometry}
\usepackage{scalerel}[2014/03/10]
\usepackage[usestackEOL]{stackengine}
\usepackage{hyperref}
\newcommand{\RR}{\mathbb{R}}
\newtheorem{theorem}{Theorem}[section]
\newtheorem{corollary}[theorem]{Corollary}
\newtheorem{lemma}[theorem]{Lemma}
\newtheorem{proposition}[theorem]{Proposition}

\theoremstyle{definition}
\newtheorem{definition}[theorem]{Definition}

\theoremstyle{remark}
\newtheorem{remark}[theorem]{Remark}

\numberwithin{equation}{section}

\def\dashint{\,\ThisStyle{\ensurestackMath{%
			\stackinset{c}{.2\LMpt}{c}{.5\LMpt}{\SavedStyle-}{\SavedStyle\phantom{\int}}}%
		\setbox0=\hbox{$\SavedStyle\int\,$}\kern-\wd0}\int}

\def\ddashint{\,\ThisStyle{\ensurestackMath{%
			\stackinset{c}{.2\LMpt}{c}{.5\LMpt+.2\LMex}{\SavedStyle-}{%
				\stackinset{c}{.2\LMpt}{c}{.5\LMpt-.2\LMex}{\SavedStyle-}{%
					\SavedStyle\phantom{\int}}}}%
		\setbox0=\hbox{$\SavedStyle\int\,$}\kern-\wd0}\int}

\def\Ol{\Omega_\ell}
\def\Onl{\Omega_{n\ell}}
\newcommand{\Jnl}{\mathcal{J}_{n\ell}}
\newcommand{\Jl}{\mathcal{J}_{\ell}}

\def\R{\mathbb{R}}

\def\N{\mathbb{N}}

\def\dist{\text{dist}}
\def\V{\mathbb{V}}
\def\U{\mathbb{U}}

\begin{document}

%
%
%
%
%
%
%
%
%






\date{}

\author{Gabriel Acosta}
\address{Gabriel Acosta \\ IMAS - CONICET and Departamento de Matem\'atica, FCEyN, Universidad de Buenos Aires, Ciudad Universitaria, 1428 Buenos Aires, Argentina.}
\email{gacosta@dm.uba.ar}

\author{Francisco M. Bersetche}
\address{Francisco M. Bersetche \\ IMAS - CONICET and Departamento de Matem\'atica, FCEyN, Universidad de Buenos Aires, Ciudad Universitaria, 1428 Buenos Aires, Argentina.}
\email{fbersetche@dm.uba.ar}

 \author{Ignacio Ceresa Dussel}
\address{Ignacio Ceresa Dussel \\ IMAS - CONICET, Ciudad Universitaria, 1428 Buenos Aires, Argentina.}
\email{iceresad@dm.uba.ar}

\author{Julio D. Rossi}
\address{Julio D. Rossi \\ Departamento de Matem\'atica y Estad\'istica, Universidad Torcuato di Tella,  Av. Figueroa Alcorta 7350, Buenos Aires, Argentina.}
\email{julio.rossi@utdt.edu}

\begin{abstract}

We study an alternating method for a system coupling a local diffusion equation with a nonlocal one under Neumann boundary conditions. We prove existence and uniqueness up to a common additive constant, and geometric convergence of the alternating method. We also discuss the corresponding conforming Galerkin approximation and the role of the compatibility condition in the discrete scheme.

\end{abstract}

\title[Local-nonlocal Neumann couplings]{A domain decomposition scheme for couplings between local and nonlocal equations with Neumann boundary conditions}
\maketitle

\section{Introduction}

The coupling of local and nonlocal diffusion models provides a way of accounting for interactions at different spatial scales within a single problem. While local models describe diffusion in terms of the derivatives of the unknown, nonlocal models account for interactions between points separated by a positive distance. For a systematic treatment of integral nonlocal diffusion models and their mathematical foundations, we refer to the monograph \cite{ElLibro}. In applications where nonlocal effects are relevant only in part of the domain, it is natural to combine the two descriptions, retaining the local model wherever it is adequate. Besides its modeling advantages, such a coupling can reduce the computational cost associated with a fully nonlocal formulation. Different approaches to the coupling of local and nonlocal models have been proposed; see, for instance, \cite{delia2,Du,GQR,ABR}. A comprehensive review of local-to-nonlocal coupling methods in diffusion and mechanics is given in \cite{SUR}.

In this paper we consider a stationary diffusion problem on a domain consisting of two disjoint regions, $\Omega_\ell$ and $\Omega_{n\ell}$. The diffusion in the former is governed by the Laplacian, whereas in the latter it is described by an integral operator with a nonnegative, symmetric and integrable kernel $G$. The interaction between the two regions is mediated by another integral operator with a second kernel $J$. Thus, the coupling is volumetric: rather than prescribing transmission conditions on a common interface, the model allows points in the two regions to interact directly through $J$. The two equations arise as the Euler--Lagrange equations of a common energy functional. We are interested both in the well-posedness of this problem and in its solution by a domain decomposition method that alternates between the local and nonlocal equations.

Our approach is closely related to that developed in \cite{ABR23}, where an alternating method for local-nonlocal couplings under Dirichlet conditions was studied. Here we address the Neumann case, which introduces additional difficulties. The energy is invariant under the simultaneous addition of a constant to both unknowns, provided that the source terms satisfy a global compatibility condition. Consequently, coercivity cannot hold on the whole product space $H^1(\Omega_\ell)\times L^2(\Omega_{n\ell})$, and the solution is determined only up to a common additive constant. A further issue is to choose a normalization that is preserved by the alternating method, rather than imposing a new constraint after each iteration.

For purely nonlocal Neumann problems, we refer to \cite{FVV,Vu23}, where general kernels and nonlocal boundary conditions are considered. The approximation of the classical heat equation with Neumann boundary conditions by nonlocal diffusion problems was studied in \cite{Cortazar-Elgueta-Rossi-Wolanski}. Schwarz methods for nonlocal problems have been analyzed in \cite{SVS}, including a Neumann formulation with a zeroth-order term, while a coupling of two regional fractional Laplacians is studied in \cite{BOQ}. In contrast, the present model combines a classical Neumann problem with a nonlocal equation, without adding a zeroth-order term to the coupled system to remove its constant nullspace. The compatibility condition concerns the two source terms together; neither source is required to have zero integral on its own subdomain.

A central ingredient of our analysis is a weighted normalization on the local component, with a weight determined by the coupling kernel $J$. This choice is dictated by the integral identities satisfied by the two decoupled problems and ensures that the alternating method preserves the normalization. We establish the Poincar\'e-type inequalities needed to prove coercivity of the coupled energy on the resulting normalized space, as well as the well-posedness of each decoupled problem. On the nonlocal region, the geometric argument relies on $\delta$-connectedness, a notion of connectedness adapted to the range of the interactions, and requires no boundary regularity of that region.

The convergence analysis presented here, differs from that given in \cite{ABR23}, and it is based on a strengthened Cauchy-Schwarz inequality for the coupling form, obtained directly from the coercivity of the coupled energy on the normalized space. This gives a common proof of geometric convergence for the continuous alternating method and its conforming Galerkin approximations. In particular, for fixed domains and kernels, it is proved that the convergence factor of the iterative method is bounded away from one independently of the approximation spaces. The interpretation of the method in terms of orthogonal projections in the energy inner product given in \cite{Lions}, is also recovered from the present approach.

Finally, numerical experiments in one and two dimensions illustrate the theoretical results and explore the dependence of the convergence factor on the interaction radius and the scaling of the kernels. In particular, they show that mesh-independent convergence does not necessarily entail robustness with respect to the interaction radius: in two dimensions, the convergence factor can become close to one for rescaled kernels approaching the local diffusion regime.

\section{The setting}

 \label{sect-setting}

Let $\Omega_\ell, \Omega_{n\ell}\subset\R^N$ be two disjoint, open, and bounded sets representing the local and nonlocal domains, respectively. The global domain is defined as $\Omega=(\overline{\Omega}_\ell\cup\overline{\Omega}_{n\ell})^\circ$. The unknowns are $u:\Omega_\ell\to\R$ and $v:\Omega_{n\ell}\to\R$. The governing equations inside each region and the coupling between these regions are described below.

We consider the coupled local-nonlocal problem:
\begin{equation}\label{problema local}
\begin{cases}
f(x)=-\Delta u(x)
+ \displaystyle\int_{\Omega_{n\ell}} J(x-y)(u(x)-v(y))\, dy
& x\in \Omega_{\ell}, \\[6pt]
\dfrac{\partial u}{\partial \eta} = 0
& \text{in } \partial \Omega_{\ell}.
\end{cases}
\end{equation}
And
\begin{equation}\label{problema no local}
g(x)=\displaystyle \int_{\Omega_{n\ell}} 
G(x-y)\bigl(v(x)-v(y)\bigr)\, dy + \int_{\Omega_{\ell}} 
J(x-y)\bigl(v(x)-u(y)\bigr)\, dy \qquad x\in \Omega_{n\ell}.
\end{equation}

 Here, the kernel $G:\R^N\to\R$ encodes the effect of a general \emph{volumetric} nonlocal interaction inside the nonlocal part of the domain, while $J:\R^N\to\R$ encodes the interaction between the nonlocal and the local regions. These kernels are nonnegative, symmetric (i.e. $J(z)=J(-z)$ and $G(z)=G(-z)$), bounded and integrable functions with the following properties

\begin{itemize}
  \item[($J_1$)]\emph{Visibility of $J$:} there exist $\delta>0$
and $C>0$ such that $J(z)>C$ for all $z$ with $\|z\|\le 2\delta$.
  \item[$(G_1)$]\emph{Visibility of $G$:} there exist $\delta>0$
  and $C>0$ such that $G(z)>C$ for all $z$ such that $\|z\|\le 2\delta$.	
 \end{itemize}
In our context, condition $(J_1)$ and $(G_1)$ guarantees the influence of nonlocality within an horizon of size at least $2\delta$.

Now, we need to state some definition about the domains.
\begin{definition}\label{def:deltaconnected}
	{\rm We say that an open set $D \subset \mathbb{R}^N$ is $\delta-$connected , with $\delta\ge 0$, if it can not be written as a disjoint union of two
		(relatively) open nontrivial sets
		that are at distance greater or equal than $\delta.$}
\end{definition}
Notice that if $D$ is $\delta$ connected then it is $\delta'$ connected for any $\delta'\ge \delta$. From Definition \ref{def:deltaconnected},
we notice that $0-$connectedness agrees with the classical notion of being connected (in particular, open connected sets are $\delta-$connected).  For $\delta>0$, Definition
\ref{def:deltaconnected} can be written in an equivalent way: an open set $D$ is $\delta-$connected if given
two points $x,y\in D$,  there exists a finite number of points $x_0,x_1,...,x_n \in D$
such that $x_0=x$,
$x_n=y$ and $\dist(x_i,x_{i+1}) <\delta$.

Loosely speaking $\delta$-connectedness combined with $(G_1)$  says that the effect of nonlocality can travel beyond the horizon $2\delta$ through the whole domain. For the rest of this paper we assume
\begin{enumerate}

\item[(1)] $\Omega_\ell$ is connected and has Lipschitz boundary, \item[(2)] $\Omega_{n\ell}$ is $\delta$-connected.

\end{enumerate}

Finally, in order to avoid trivial couplings in any of the two cases, we assume that  $\Omega_{\ell}$ and $\Omega_{n\ell}$ are close enough (closer than the horizon of the involved kernel)
\begin{enumerate}
	\item[$(P1)$]  $\dist ( \Omega_{\ell},\Omega_{n\ell})<\delta$.
\end{enumerate}

Back to the coupled problem, since we are dealing with a Neumann problem, we need to assume that the external sources $f$ and $g$ satisfy
\begin{equation}
	\int_{\Omega_\ell} f(x) dx +\int_{\Omega_{n\ell}} g(x) dx = 0.
\end{equation}
We will look for solutions in the following Hilbert space
 $$X_0=\left\{(u,v)\in H^1(\Omega_{\ell})\times L^2(\Omega_{n\ell}):  \int_{\Omega_{\ell}}\displaystyle \left( \int_{\Omega_{n\ell}}J(x-y)\,dy\right)  u(x)\,dx = 0\right\}.$$
 For convenience we will call $\mathcal{J}_{n\ell}(x)=\displaystyle\int_{\Omega_{n\ell}}J(x-y)\, dy$ and $$H^1_c=\left\{u\in H^1(\Omega_{\ell}): \int_{\Omega_{\ell}}\mathcal{J}_{n\ell}(x) u(x)\,dx = 0\right\}.$$  This is a closed subspace of $H^1(\Omega_{\ell})$ as is the pre-image of $0$ by the continuous functional $u\to  \int_{\Omega_{\ell}}\mathcal{J}_{n\ell}(x) u(x)\,dx $.
Moreover, we prove that we have a Poincare type inequality in $H^1(\Omega_{\ell})$.
\begin{theorem}
\label{teo:Poincare}
	 There exists a constant $C>0$, independent of $u$, such that for every $u\in H^1_c$, $$\|u\|_{L^2(\Omega_{\ell})}\leq C\|\nabla u\|_{L^2(\Omega_{\ell})}.$$
\end{theorem}
\begin{proof}
	We argue by contradiction. Suppose the inequality does not hold. Then there exists a sequence $\{u_n\}_{n\in\N}\subset H^1_c$ with $\|u_n\|_{L^2(\Omega_{\ell})}=1$ and $\|\nabla u_n\|_{L^2(\Omega_{\ell})}\to0$. The sequence $\{u_n\}$ is bounded in $H^1(\Omega_{\ell})$, hence, up to a subsequence, $u_n\rightharpoonup u$ weakly in $H^1(\Omega_{\ell})$. From $\nabla u_n\to0$ in $L^2$, we deduce $\nabla u=0$, so $u$ is constant, say $u\equiv c$.
	
	Since the linear functional $w\mapsto\int_{\Omega_{\ell}}\mathcal{J}_{n\ell}(x)w(x)\,dx$ is continuous on $L^2(\Omega_{\ell})$, and the embedding $H^1(\Omega_{\ell})\hookrightarrow L^2(\Omega_{\ell})$ is compact, the weak convergence $u_n\rightharpoonup u$ in $H^1$ implies strong convergence $u_n\to u$ in $L^2$. Thus we can pass to the limit in the constraint $u_n\in H^1_c$:
	$$
	0 = \lim_{n\to\infty} \int_{\Omega_{\ell}} \mathcal{J}_{n\ell}(x) u_n(x)\,dx = \int_{\Omega_{\ell}} \mathcal{J}_{n\ell}(x) u(x)\,dx = c \int_{\Omega_{\ell}} \mathcal{J}_{n\ell}(x)\,dx.
	$$
	It remains to show that $\int_{\Omega_{\ell}} \mathcal{J}_{n\ell}(x)\,dx > 0$. By condition $(P1)$, $\mathrm{dist}(\Omega_\ell,\Omega_{n\ell})<\delta$. Hence, the set
	$$
	A := \{ x\in \Omega_\ell : \mathrm{dist}(x,\Omega_{n\ell}) < \delta \}
	$$
	is nonempty and open (since $\Omega_\ell$ and $\Omega_{n\ell}$ are open), and thus has positive Lebesgue measure. For any $x\in A$, there exists a point $y_x\in\Omega_{n\ell}$ such that $|x-y_x|<\delta$. By the visibility condition  $(J_1)$, for all $y\in\Omega_{n\ell}$ with $|y-y_x|<\delta$ (which implies $|x-y|\le |x-y_x|+|y_x-y|<2\delta$), we have $J(x-y)\ge C_J>0$. Consequently,
	$$
	\mathcal{J}_{n\ell}(x) = \int_{\Omega_{n\ell}} J(x-y)\,dy \ge \int_{\Omega_{n\ell}\cap B(y_x,\delta)} C_J\,dy \ge C_J \, |\Omega_{n\ell}\cap B(y_x,\delta)| > 0.
	$$
	Therefore,
	$$
	\int_{\Omega_{\ell}} \mathcal{J}_{n\ell}(x)\,dx \ge \int_{A} \mathcal{J}_{n\ell}(x)\,dx > 0.
	$$
	From $c\int_{\Omega_{\ell}} \mathcal{J}_{n\ell}(x)\,dx = 0$ we conclude $c=0$, i.e., $u\equiv0$. Since $u_n\to u$ strongly in $L^2(\Omega_{\ell})$, we obtain $\|u_n\|_{L^2(\Omega_{\ell})}\to0$, contradicting the assumption $\|u_n\|_{L^2(\Omega_{\ell})}=1$. This completes the proof.
\end{proof}

We write $\Jl(x)=\int_{\Ol}J(x-y)\,dy$ and let $\kappa>0$ be a common lower bound in $(J_1)$ and $(G_1)$. The following observation will be used in the nonlocal coercivity argument.
\begin{lemma}\label{lem:geometry}
Let
$$
A_1=\{x\in \Ol: \dist(x,\Onl)<\delta\}, \qquad B_1=\{y\in \Onl: \dist(y,\Ol)<\delta\},
$$
and, for $i\ge 1$, $B_{i+1}=\{y\in \Onl: \dist(y,B_i)<\delta\}$. Then
\begin{itemize}
\item[(a)] $A_1$ and $B_1$ are nonempty open sets, $B_i\subseteq B_{i+1}$ for every $i$, and there exists $i_0$ such that $B_{i_0}=\Onl$;
\item[(b)] the numbers
$$
m_A=\inf_{x\in A_1}|\Onl\cap B(x,2\delta)|,\qquad
m_B=\inf_{y\in B_1}|\Ol\cap B(y,2\delta)|,\qquad
m_i=\inf_{y\in B_{i+1}}|B_i\cap B(y,2\delta)|,
$$
are positive;
\item[(c)] $\Jnl(x)\ge \kappa m_A$ for every $x\in A_1$ and $\Jl(y)\ge \kappa m_B$ for every $y\in B_1$. In particular $\int_{\Ol}\Jnl>0$ and $\int_{\Onl}\Jl>0$.
\end{itemize}
\end{lemma}
\begin{proof}
(a) $A_1$ and $B_1$ are nonempty by $(P1)$, and all the sets involved are open since the distance to a set is a continuous function. The inclusion $B_i\subseteq B_{i+1}$ is clear. Fix $x\in B_1$ and let $y\in\Onl$. By (2) there is a chain $x_0=x,x_1,\dots,x_n=y$ in $\Onl$ with $|x_j-x_{j+1}|<\delta$, and by induction $x_j\in B_{j+1}$; hence $y\in B_{n+1}$. Since $\Onl$ is bounded, it is covered by finitely many cubes $Q_1,\dots,Q_q$ of diameter smaller than $\delta$. If a chain visits the same cube at two indices $j<k$, then $|x_j-x_k|<\delta$ and the points $x_{j+1},\dots,x_{k-1}$ can be removed from the chain. Hence we may assume $n<q$, and $B_q=\Onl$, so $i_0=q$ works.

(b) For a measurable set $S$ the function $y\mapsto |S\cap B(y,2\delta)|=(\chi_S*\chi_{B(0,2\delta)})(y)$ is continuous. Let $y\in \overline{B_{i+1}}$. Then $\dist(y,B_i)\le \delta$, so there exists $z\in \overline{B_i}$ with $|y-z|\le\delta$, and therefore $B(z,\delta)\subseteq B(y,2\delta)$. Since $B_i$ is open and $z\in\overline{B_i}$, we have $|B_i\cap B(z,\delta)|>0$. Thus $y\mapsto |B_i\cap B(y,2\delta)|$ is continuous and positive on the compact set $\overline{B_{i+1}}$, and $m_i>0$. The same argument, with $\Onl$ in place of $B_i$ and $\overline{A_1}$ in place of $\overline{B_{i+1}}$, gives $m_A>0$; with $\Ol$ and $\overline{B_1}$ it gives $m_B>0$.

(c) Let $x\in A_1$. By $(J_1)$,
$$
\Jnl(x)=\int_{\Onl}J(x-y)\, dy\ge \int_{\Onl\cap B(x,2\delta)}J(x-y)\, dy\ge \kappa|\Onl\cap B(x,2\delta)|\ge \kappa m_A.
$$
The bound for $\Jl$ is analogous. The last claim follows since $A_1$ and $B_1$ are nonempty open sets.
\end{proof}

\begin{corollary}\label{cor:Poincare-l}
There exists a constant $C>0$ such that
$$
\|u\|^2_{L^2(\Ol)}\le C\Big(\|\nabla u\|^2_{L^2(\Ol)}+\int_{\Ol}\Jnl(x) u(x)^2\, dx\Big) \qquad \mbox{for every } u\in H^1(\Ol).
$$
\end{corollary}
\begin{proof}
Let $\mu=\int_{\Ol}\Jnl u\big/\int_{\Ol}\Jnl$ and $u_c=u-\mu\in H^1_c$. Then
$$
\int_{\Ol}\Jnl u^2=\int_{\Ol}\Jnl u_c^2+2\mu\int_{\Ol}\Jnl u_c+\mu^2\int_{\Ol}\Jnl\ge \mu^2\int_{\Ol}\Jnl ,
$$
and by Theorem \ref{teo:Poincare}
$$
\|u\|^2_{L^2(\Ol)}\le 2\|u_c\|^2_{L^2(\Ol)}+2\mu^2|\Ol|\le 2C^2\|\nabla u\|^2_{L^2(\Ol)}+\frac{2|\Ol|}{\int_{\Ol}\Jnl}\int_{\Ol}\Jnl u^2 ,
$$
and the corollary follows. \end{proof}

\begin{lemma}\label{lem:Poincare-nl}
There exists a constant $C_P>0$ such that
$$
\|v\|^2_{L^2(\Onl)}\le C_P\Big(\int_{\Onl}\Jl(x)v(x)^2\, dx+\int_{\Onl}\int_{\Onl}G(x-y)(v(x)-v(y))^2\, dy\, dx\Big)\qquad \mbox{for every } v\in L^2(\Onl).
$$
\end{lemma}
\begin{proof}
Let $B_i$, $m_B$, $m_i$ and $i_0$ be as in Lemma \ref{lem:geometry}, and write $\|v\|_i=\|v\|_{L^2(B_i)}$. By Lemma \ref{lem:geometry} (c),
$$
\|v\|_1^2\le \frac{1}{\kappa m_B}\int_{\Onl}\Jl(x) v(x)^2\, dx .
$$
Let now $y\in B_{i+1}$ and $B_i^y=B_i\cap B(y,2\delta)$. For $x\in B_i^y$ we have $|x-y|<2\delta$, hence $G(x-y)\ge \kappa$ by $(G_1)$. Since $v(y)^2\le 2(v(x)-v(y))^2+2v(x)^2$,
$$
|B_i^y|\, v(y)^2\le 2\int_{B_i^y}(v(x)-v(y))^2\, dx+2\int_{B_i}v(x)^2\, dx .
$$
Integrating in $y\in B_{i+1}$ and using Lemma \ref{lem:geometry} (b),
$$
m_i\|v\|_{i+1}^2\le \frac{2}{\kappa}\int_{\Onl}\int_{\Onl}G(x-y)(v(x)-v(y))^2\, dx\, dy+2|\Onl|\,\|v\|_i^2 .
$$
Iterating this inequality for $i=1,\dots,i_0-1$ and using $B_{i_0}=\Onl$ we get the claim.
\end{proof}

Observe that the coupled system is a variational problem with the following energy 
\begin{equation}\label{def:funcional_dirichlet.intro.2299}
\begin{array}{l}
\displaystyle
E (u,v):=\int_{\Omega_\ell} \frac{|\nabla u(x)|^2}{2} \, dx + \frac{1}{4}\int_{\Omega_{n\ell}}\int_{\Omega_{n\ell}} G(x-y)(v(y)-v(x))^2\, \, dy\, dx
\\[10pt]
  \qquad \qquad \displaystyle + \frac{1}{2}\int_{\Omega_{n\ell}}\int_{\Omega_{\ell}} J(x-y)(u(y)-v(x))^2\, dydx - \int_{\Omega_\ell} f(x) u(x) dx-\int_{\Omega_{n\ell}} g(x)  v(x) dx.
\end{array}
\end{equation}

Let us prove this last statement. We first compute the derivative in the direction $(\phi,0)$, for $\phi\in H^1(\Omega_\ell)$, keeping $v$ fixed,
\begin{align*}
	\frac{dE(u+\epsilon\phi,v)}{d\epsilon}\Big|_{\epsilon=0}
	&= \int_{\Omega_{\ell}} \nabla u \cdot \nabla\phi \, dx \\
	&\quad + \int_{\Omega_{\ell}}\int_{\Omega_{n\ell}} J(x-y)(u(x)-v(y)) \phi(x) \, dy dx \\
	&\quad - \int_{\Omega_{\ell}} f(x) \phi(x) \, dx.
\end{align*}
Setting the total derivative to zero for all admissible $\phi$ gives the first variational equation, which is precisely the weak form of the local equation \eqref{problema local}. 
Now we fix $u$ and consider $v + \epsilon \psi$. We have,
\begin{align*}
	\frac{dE(u,v+\epsilon\psi)}{d\epsilon}\Big|_{\epsilon=0}
	&= \int_{\Omega_{n\ell}} \int_{\Omega_{n\ell}} G(x-y)(v(x)-v(y)) \psi(x) \, dy dx \\
	&\quad - \int_{\Omega_{n\ell}}\int_{\Omega_{\ell}} J(x-y)(u(y)-v(x)) \psi(x) \, dy dx \\
	&\quad - \int_{\Omega_{n\ell}} g(x) \psi(x) \, dx.
\end{align*}

Setting these derivatives to zero for all $\phi\in H^1(\Omega_\ell)$ and $\psi\in L^2(\Omega_{n\ell})$ yields the weak formulation of the coupled system. For a minimizer on $X_0$ the same conclusion holds by compatibility: given $(\phi,\psi)$, subtract the common constant $c=\int_{\Ol}\Jnl\phi/\int_{\Ol}\Jnl$ to obtain a direction in $X_0$. The derivative of $E$ in the direction $(c,c)$ vanishes, since the quadratic part is invariant under common translations and $\int_{\Ol}f+\int_{\Onl}g=0$.

\section{Existence of solutions}\label{sect-existence}
Now we are going to look for a solution of the coupled problem, minimizing the energy. Let us define problem $(E)$,  
$$
(E)\qquad 
(u_0,v_0)=\mathop{\arg \min}\limits_{
(u,v)\in X_0} E(u,v).
$$
Next we show that $(u_0,v_0)$ is well defined as an element of $X_0$. 
\begin{theorem}
\label{thm:exanduni}
	Let $f\in L^2(\Omega_{\ell})$ and $g\in L^2(\Omega_{n\ell})$ both satisfying the compatibility condition
	$$
	\int_{\Omega_{\ell}} f(x)\,dx
	+
	\int_{\Omega_{n\ell}} g(x)\,dx
	=0.
	$$
	Then there exists a unique solution $ (u_0,v_0)\in X_0$
	to $(E)$.
	
\end{theorem}

\begin{proof}
	Let $F: X_0 \to \mathbb{R}$ be the quadratic part of the energy, given by
	\begin{align*}
		F(u,v)&=\frac{1}{2} \int_{\Omega_\ell} |\nabla u(x)|^2{\,dx}+
		\frac{1}{4}\int_{\Omega_{n\ell}}\int_{\Omega_{n\ell}} G(x-y)(v(y)-v(x))^2\, dy\, dx
		\\&+ \frac{1}{2}\int_{\Omega_{n\ell}}\int_{\Omega_{\ell}} J(x-y)(u(y)-v(x))^2\, dydx.
	\end{align*}
	$F$ is a continuous functional, indeed, it is straightforward to see that
	$$
	|F(u,v)|\leq C(\|u\|_{H^1(\Omega_{\ell})}^2+\|v\|_{L^2(\Omega_{n\ell})}^2)
	$$ where $C$ depends on the $L^\infty$ norm of $G$ and $J$, and on the size of the domains. Moreover, it is clearly convex.
	 
	Let us now show that $F$ is coercive. Let ${(u_k,v_k)}\subset X_0$ be a sequence such that
	 $$F(u_k,v_k)\to 0$$
	 $$\int_{\Omega_{\ell}} u_k^2(x)\,dx + \int_{\Omega_{n\ell}} v_k^2(x)\,dx=1$$
	Since each term in the energy is nonnegative, we have
$\|\nabla u_k\|_{L^2(\Omega_\ell)}\to 0$.
Now, since $(u_k,v_k)\in X_0$, we have $u_k\in H^1_c$.
Hence, by Theorem \ref{teo:Poincare},
$$
\|u_k\|_{L^2(\Omega_\ell)}
\leq C\|\nabla u_k\|_{L^2(\Omega_\ell)}
\to 0,
$$
and then 
	$$
	u_k \to 0 \text{ in } H^1(\Omega_{\ell}).
$$  

 From the convergence of the energy we also obtain
	\begin{equation}\label{eq:G}
\int_{\Omega_{n\ell}}\!\!\int_{\Omega_{n\ell}}
	G(x-y)\,|v_k(x)-v_k(y)|^2\,dy\,dx\rightarrow 0
	\end{equation}
    and
	\begin{equation}\label{eq:J}
\int_{\Omega_{\ell}}\!\!\int_{\Omega_{n\ell}}
	J(x-y)\,|u_k(x)-v_k(y)|^2\,dy\,dx\rightarrow 0.
	\end{equation}
	However,
	\begin{align*}
\int_{\Omega_{\ell}}\!\!\int_{\Omega_{n\ell}}
	J(x-y)\,|u_k(x)-v_k(y)|^2\,dy\,dx = &\int_{\Omega_{\ell}}\int_{\Omega_{n\ell}}
	J(x-y)\,(u_k(x))^2\,dy\,dx \\&- 2\int_{\Omega_{\ell}}\int_{\Omega_{n\ell}}
	J(x-y)\,u_k(x)v_k(y)\,dy\,dx\\&
+\int_{\Omega_{\ell}}\int_{\Omega_{n\ell}}
	J(x-y)\,(v_k(y))^2\,dy\,dx
	\end{align*}
	The first term converges to $0$ from Fubini and the boundedness of   $J$ in $L^1(\R^n)$, indeed
	$$
	\int_{\Omega_{\ell}}\int_{\Omega_{n\ell}}
	J(x-y)\,(u_k(x))^2\,dy\,dx =\int_{\Omega_{\ell}}\,(u_k(x))^2 \int_{\Omega_{n\ell}}
	J(x-y)\,dy\,dx \to 0.
	$$
	Similarly, using that $\int_{\Omega_{n\ell}} v_k^2(x)\,dx \le 1$, the second term converges to $0$ . Hence, for the last term we get that 
	$$
	\int_{\Omega_{\ell}}\int_{\Omega_{n\ell}}
	J(x-y)\,(v_k(y))^2\,dy\,dx\to 0.
	$$
The preceding limits, together with Lemma \ref{lem:Poincare-nl}, imply that $\|v_k\|_{L^2(\Omega_{n\ell})}\to0$. This contradicts the normalization
$\int_{\Omega_{\ell}} u_k^2(x)\,dx + \int_{\Omega_{n\ell}} v_k^2(x)\,dx=1$, since  $\|u_k\|_{L^2(\Omega_\ell})\to0$,  and proves coercivity. In particular, using also the gradient term, we have $F(u,v)\ge C(\|u\|_{H^1(\Ol)}^2+\|v\|_{L^2(\Onl)}^2)$ on $X_0$.

 Finally, since $E(u,v)=F(u,v)-\bigl(\int_{\Omega_{\ell}}f(x)u(x)\,dx+\int_{\Omega_{n\ell}}g(x)v(x)\,dx\bigr)$ and the second term is linear and continuous, by the direct method of the calculus of variations we get that $E$ has a unique minimizer in $X_0$.   Here uniqueness follows from strict convexity, a consequence of the coercivity of the quadratic form. \end{proof}
\begin{corollary}
	The coupled system \eqref{problema local}--\eqref{problema no local} admits a unique weak solution in $X_0$.
\end{corollary}

 Every weak solution differs from the normalized solution by a common additive constant. Indeed, subtracting the weighted mean of its local component gives a weak solution in $X_0$, which is unique.

\subsection{The decoupled local and nonlocal problems}

On one hand, for a \emph{given} $v \in L^2(\Omega_{n\ell})$, we define the operator 
$$
L_{\ell}^f(v) = u,
$$
where $u$ is the solution to \eqref{problema local} in the local domain $\Omega_\ell$. Note that by using the notation $L_{\ell}^f$, we are \emph{not} claiming that the pair $(u, v)$ is a solution to the full coupled system \eqref{problema local}--\eqref{problema no local}, but only that $u$ is the specific solution to \eqref{problema local} associated with that particular $v$. In the case $f=0$, we omit the superscript and simply write $L_\ell(v)$. 

The value $u = L_{\ell}^f(v) \in H^1(\Omega_{\ell})$ can be obtained as the unique minimizer of the energy functional:
$$
\begin{aligned}
E_\ell (u) &= \frac{1}{2} \int_{\Omega_\ell} |\nabla u|^2(x) \, dx + \frac{1}{2}\int_{\Omega_{\ell}} u(x)^2 \left( \int_{\Omega_{n\ell}} J(x-y) \, dy \right) dx \\
&\quad - \int_{\Omega_\ell} f(x) u(x) \, dx - \int_{\Omega_{\ell}} u(x) \left( \int_{\Omega_{n\ell}} J(x-y) v(y) \, dy \right) dx.
\end{aligned}
$$
The following lemma establishes that this operator is well-defined.
\begin{lemma}
\label{lema.est.u}
	The operator $L_{\ell}^f: L^2(\Omega_{n\ell}) \to H^1(\Omega_{\ell})$ is well-defined and continuous.
\end{lemma}

\begin{proof}
	First, we prove the existence and uniqueness of a minimizer for $E_\ell$. 
	Let $F: H^1(\Omega_\ell) \to \mathbb{R}$ be the quadratic part of the functional $E_\ell$, i.e.,
	$$
 F(u) = \frac{1}{2} \int_{\Omega_\ell} |\nabla u(x)|^2 \, dx + \frac12\int_{\Omega_{\ell}} u(x)^2 \left( \int_{\Omega_{n\ell}} J(x-y) \, dy \right) dx.
	$$
	$F$ is continuous and convex, since it is a sum of quadratic terms and the kernel $J$ is bounded and non‑negative.
	
	To prove coercivity, assume by contradiction that it does not hold. 
	Then there exists a sequence $\{u_n\} \subset H^1(\Omega_\ell)$, 
	 $\|u_n\|_{L^2(\Omega_{\ell})} = 1$, and $F(u_n) \to 0$. 
	Since both terms in $F$ are non‑negative, we must have $\int_{\Omega_\ell} |\nabla u_n|^2 \, dx \to 0$. 
	Together with $\|u_n\|_{L^2}=1$, this implies that $\{u_n\}$ is bounded in $H^1(\Omega_\ell)$. 
	Hence, up to a subsequence, $u_n \rightharpoonup u$ weakly in $H^1(\Omega_\ell)$ and strongly in $L^2(\Omega_\ell)$. 
	From $\nabla u_n \to 0$ in $L^2$ we deduce that $\nabla u = 0$, so $u$ is constant, i.e. $u \equiv k$.
	
	Now, take $A_1=\{x\in \Omega_\ell: \operatorname{dist}(x,\Omega_{n\ell})< \delta\}$. Observe that,  by Lemma \ref{lem:geometry}(c),  there exists a constant $C_2 > 0$ such that
	$$
	\int_{\Omega_{\ell}} u_n(x)^2 \left( \int_{\Omega_{n\ell}} J(x-y) \, dy \right) dx\geq C_2 	\int_{{A_1}} u_n(x)^2 dx.
	$$
	Since the the left-hand side converges to zero  we obtain that $u_n\to 0$ in $L^2(A_1)$.
	Since $u$ is constant on $\Omega_\ell$, say $u \equiv k$, and we have shown $u_n \to 0$ in $L^2(A_1)$, it follows that $k = 0$ (because $A_1$ has positive measure). Hence $u \equiv 0$ in $\Omega_\ell$. By the compact embedding $H^1(\Omega_\ell) \hookrightarrow L^2(\Omega_\ell)$, the weak convergence $u_n \rightharpoonup 0$ implies strong convergence $u_n \to 0$ in $L^2(\Omega_\ell)$,which is a contradiction.
	Thus $F$ is coercive.
	
	Finally, since the linear part
	$$
	\mathcal{L}(u) = \int_{\Omega_{\ell}} f(x)u(x)\,dx + \int_{\Omega_{\ell}} u(x) \left( \int_{\Omega_{n\ell}} J(x-y) v(y) \, dy \right) dx
	$$
	is continuous on $H^1(\Omega_\ell)$, by direct method of the calculus of variations, $E_{\ell}$ admits a unique minimizer in $H^1(\Omega_\ell)$.
	
	To prove that is bounded, as the minimizer is weak solution of 
	$$
	f(x)=-\Delta u(x)
	+ \displaystyle\int_{\Omega_{n\ell}} J(x-y)(u(x)-v(y))\, dy.
	$$
	Multiplying both sides of this identity by $u$, integrating over $\Omega_\ell$, using  the coercivity of the local quadratic form and the fact that
	the continuous function $\int_{\Omega_{n\ell}} J(x-y) \, dy$ is nonnegative and that $\int_{\Omega_{n\ell}} J(x-
    y)v(y) \, dy$
	defines a continuous operator on $L^2$, we obtain
	$$
	\|u\|_{H^1(\Omega_\ell)} \leq C \left( \|f\|_{L^2(\Omega_\ell)} + \|v\|_{L^2(\Omega_{n\ell})} \right).
	$$
\end{proof}

On the other hand, \emph{given} $u \in H^1 (\Omega_\ell)$, we let 
$$
L_{n\ell}^g (u) = v
$$
where $v\in L^2 (\Omega_{n\ell})$ is the solution to \eqref{problema no local} (recall that we are \emph{not} claiming that $(u
,v)$ is a solution for the coupled system
\eqref{problema local}, \eqref{problema no local}). We reserve the notation $L_{n\ell}$ for the case $g=0$.
Notice that $v$ can be obtained minimizing the functional
$$
\begin{array}{l}
	\displaystyle
  E_{n\ell} (v) = \frac14 \int_{\Omega_{n\ell}} \int_{\Omega_{n\ell}}\!\! G(x-y)(v(y)-v(x))^2\, d y  \, d x 
	+ \frac12\int_{\Omega_{n\ell}} \int_{\Omega_\ell} J(x-y) v(x)^2\,dy\,dx \\[10pt]
	\qquad \qquad \displaystyle
	- \int_{\Omega_{n\ell}} g(x) v(x) d x -
	\int_{\Omega_{n\ell}} v(x) \int_{\Omega_{\ell}} J(x-y) u(y) d y  d x.
\end{array}
$$

Our next lemma says that this operator $L_{n\ell}^g $ is well defined and bounded.

\begin{lemma} \label{lema.est.v}

The operator $L_{n\ell}^g:L^2(\Omega_\ell)\to L^2(\Omega_{n\ell})$ is well defined and is continuous.

\end{lemma}
\begin{proof}
	Let $F$ be defined as 
	\begin{align*}
F(v)=\frac{1}{4}\int_{\Omega_{n\ell}}\int_{\Omega_{n\ell}}  
			G(x-y)\bigl(v(x)-v(y)\bigr)^2\, dy\, dx +\frac{1}{2}\int_{\Omega_{n\ell}}  \int_{\Omega_{\ell}}J(x-y)v(x)^2\, dy\, dx.
	\end{align*}

By Lemma \ref{lem:Poincare-nl}, $F$ is coercive on $L^2(\Omega_{n\ell})$. Moreover, $F$ is clearly convex (it is a sum of nonnegative quadratic terms) and continuous with respect to strong convergence in $L^2(\Omega_{n\ell})$ (due to the boundedness of the kernels $G$ and $J$). It is a standard result that a convex and strongly continuous functional on a Banach space is weakly lower semicontinuous. Therefore, $F$ is weakly lower semicontinuous.
 
 Also, the functional
 $$
 I(v)=\int_{\Omega_{n\ell}} g(x) v(x) \, dx +
 \int_{\Omega_{n\ell}} v(x) \int_{\Omega_{\ell}} J(x-y) u(y) \, dy \, dx
 $$
is a continuous linear functional on $L^2(\Omega_{n\ell})$, thanks to the assumptions $g\in L^2(\Omega_{n\ell})$, $u\in L^2(\Omega_\ell)$ and the boundedness of $J$. Since $F$ is coercive and positive definite, the direct method gives a unique minimizer, which solves \eqref{problema no local}. Testing the equation with $v$ and using coercivity gives $\|v\|_{L^2(\Onl)}\le C(\|g\|_{L^2(\Onl)}+\|u\|_{L^2(\Ol)})$.
\end{proof}

\begin{remark}
The compatibility identities associated with Lemmas \ref{lema.est.u} and 
\ref{lema.est.v} propagate through the operators as follows. Let 
$u=L_\ell^f(v)$. Since $u$ solves the weak form of \eqref{problema local} for every 
test function in $H^1(\Omega_\ell)$, taking $\phi\equiv 1$ annihilates the 
gradient term and, by Fubini and the symmetry of $J$, we obtain
\begin{equation}\label{eq:compat-loc}
  \int_{\Omega_\ell}\mathcal J_{n\ell}(x)\,L_\ell^f(v)(x)\,dx
  =\int_{\Omega_{n\ell}}\mathcal J_{\ell}(y)\,v(y)\,dy+\int_{\Omega_\ell}f(x)\,dx .
\end{equation}
In particular, if $\displaystyle\int_{\Omega_{n\ell}}\mathcal J_{\ell}(y)\,v(y)\,dy=c$, 
then $\displaystyle\int_{\Omega_\ell}\mathcal J_{n\ell}(x)\,L_\ell^f(v)(x)\,dx
=c+\int_{\Omega_\ell}f(x)\,dx$.

Analogously, let $v=L_{n\ell}^g(u)$. Testing \eqref{problema no local} with 
$\psi\equiv 1$, the term associated with $G$ vanishes by its symmetry, yielding
\begin{equation}\label{eq:compat-nloc}
  \int_{\Omega_{n\ell}}\mathcal J_{\ell}(x)\,L_{n\ell}^g(u)(x)\,dx
  =\int_{\Omega_\ell}\mathcal J_{n\ell}(y)\,u(y)\,dy+\int_{\Omega_{n\ell}}g(x)\,dx .
\end{equation}
Consequently, in the homogeneous case $f=g=0$ both operators preserve the 
value of the constraint exactly. Moreover,  for a solution of the coupled system,
 adding \eqref{eq:compat-loc} 
and \eqref{eq:compat-nloc} recovers the global compatibility condition 
$\int_{\Omega_\ell}f+\int_{\Omega_{n\ell}}g=0$.
\end{remark}
 
\section{Alternating method} \label{sect-alternating}
With these two operators we define, for a given
$u_0$, the alternating method $(M)$ given by the sequence
$$(M) \, \begin{cases}
v_{n+1} &= L_{n \ell}^g (u_{n}) \\
u_{n+1} &= L_{\ell}^f (v_{n+1}).
\end{cases}
$$

\begin{lemma}[conservation of the normalization]\label{lem:conservation}
Let $f$ and $g$ satisfy the global compatibility condition. Then, along $(M)$,
$$
\int_{\Ol}\Jnl(x)u_{n+1}(x)\, dx=\int_{\Ol}\Jnl(x)u_{n}(x)\, dx\qquad \mbox{for every } n\ge 0 .
$$
In particular, if $u_0\in H^1_c$ then $u_n\in H^1_c$ for every $n$.
\end{lemma}
\begin{proof}
By \eqref{eq:compat-loc}, \eqref{eq:compat-nloc} and compatibility,
$$
\int_{\Ol}\Jnl u_{n+1}=\int_{\Onl}\Jl v_{n+1}+\int_{\Ol}f=\int_{\Ol}\Jnl u_{n}+\int_{\Onl}g+\int_{\Ol}f=\int_{\Ol}\Jnl u_{n}.
$$
\end{proof}

\begin{remark}\label{rem:f=0}
Convergence of $(M)$ to the normalized solution $(u,v)$ of our problem with general $f$ and $g$ follows by proving convergence to zero for $f=g=0$, provided $u_0\in H_c^1$. Indeed, the errors satisfy
$$v_{n+1}-v=L_{n\ell}(u_n-u),\qquad u_{n+1}-u=L_\ell(v_{n+1}-v).$$
For arbitrary $u_0$, the limit is instead $(u+c,v+c)$, with $c=\int_{\Ol}\Jnl u_0/\int_{\Ol}\Jnl$.
\end{remark}

Following \cite{Lions},  we equip $X_0$ with the norm 
$$
\begin{array}{l}
\displaystyle
\| (u,v) \|_{X_0}^2:=\int_{\Omega_\ell} \frac{|\nabla u(x)|^2}{2} \, dx + \frac{1}{4}\int_{\Omega_{n\ell}}\int_{\Omega_{n\ell}} G(x-y)(v(y)-v(x))^2\, \, dy\, dx
\\
\qquad \qquad\qquad\qquad\qquad \displaystyle + \frac{1}{2}\int_{\Omega_{n\ell}}\int_{\Omega_{\ell}} J(x-y)(u(y)-v(x))^2\, dydx.
\end{array}
$$
\begin{lemma}\label{lemma:equivH}
The space $X_0$ is a Hilbert space, with a norm equivalent to that of the product space  $H^1 (\Omega_\ell) \times L^2 (\Omega_{n\ell})$.
\end{lemma}
\begin{proof}
The obvious inner product associated to $\| (u,v) \|_{X_0}$ is
\begin{equation}\label{eq:p.i}
\begin{aligned}
	\langle (u, v), (\phi, \psi) \rangle_{X_0} &= \frac{1}{2}\int_{\Omega_\ell} \nabla u \cdot \nabla \phi \, dx \\
	&\quad + \frac{1}{4}\int_{\Omega_{n\ell}}\int_{\Omega_{n\ell}} G(x-y) \big(v(y)-v(x)\big) \big(\psi(y)-\psi(x)\big) \, dy dx \\
	&\quad + \frac{1}{2}\int_{\Omega_{n\ell}}\int_{\Omega_{\ell}} J(x-y) \big(u(y)-v(x)\big)\big(\phi(y)-\psi(x)\big) \, dy dx
\end{aligned}
\end{equation}
On one hand, by the boundedness of $G$ and $J$, there exists a constant $C_1$ such that
\begin{equation}
	\|(u,v)\|_{X_0}^2\leq C_1(\|u\|_{H^1(\Omega_{\ell})}^2+\|v\|_{L^2(\Omega_{n\ell})}^2).
\end{equation}
The lower bound follows directly from the coercivity estimate in the proof of existence. Since $X_0$ is a closed subspace of the product space, completeness follows. 
 \end{proof}

Set $L^2_c=\{v\in L^2(\Onl):\int_{\Onl}\Jl v=0\}$. We introduce the bilinear forms
\begin{align*}
a(u,\phi)&=\int_{\Ol}\nabla u\cdot\nabla\phi\,dx+\int_{\Ol}\Jnl u\phi\,dx,\\
b(v,\psi)&=\frac12\int_{\Onl}\int_{\Onl}G(x-y)(v(x)-v(y))(\psi(x)-\psi(y))\,dy\,dx\\
&\quad+\int_{\Onl}\Jl v\psi\,dx,\\
c(u,v)&=\int_{\Ol}\int_{\Onl}J(x-y)u(x)v(y)\,dy\,dx.
\end{align*}
By Lemmas \ref{lema.est.u} and \ref{lema.est.v}, more precisely by the coercivity estimates for their quadratic parts, $a$ and $b$ define equivalent Hilbert norms $\|u\|_a=\sqrt{a(u,u)}$ and $\|v\|_b=\sqrt{b(v,v)}$ on $H^1(\Ol)$ and $L^2(\Onl)$, respectively. Moreover,
\begin{equation}\label{eq:energy-blocks}
2\|(u,v)\|_{X_0}^2=a(u,u)+b(v,v)-2c(u,v).
\end{equation}
By Lemma \ref{lemma:equivH} and the boundedness of the diagonal forms there exist $C_0,C_1>0$ such that, for $(u,v)\in X_0$,
\begin{align*}
2\|(u,v)\|_{X_0}^2&\ge C_0(\|u\|_{H^1(\Ol)}^2+\|v\|_{L^2(\Onl)}^2),\\
a(u,u)+b(v,v)&\le C_1(\|u\|_{H^1(\Ol)}^2+\|v\|_{L^2(\Onl)}^2).
\end{align*}
Combining these estimates we obtain, for some $0<\alpha<1$ depending only on the domains and kernels,
\[
a(u,u)+b(v,v)-2c(u,v)\ge\alpha(a(u,u)+b(v,v)).
\]
Since $X_0=H^1_c\times L^2(\Onl)$, the same inequality holds for $(tu,\pm t^{-1}v)$ for every $t>0$. Minimizing in $t$ (with the zero-component cases immediate) yields
\begin{equation}\label{eq:strengthened-CS}
|c(u,v)|\le q\|u\|_a\|v\|_b,\qquad q=1-\alpha<1,\quad (u,v)\in X_0.
\end{equation}

We now give the convergence argument in a form that applies to both continuous and conforming discrete spaces.
\begin{proposition}\label{prop:unified-convergence}
Let $U\subset H^1(\Ol)$ and $W\subset L^2(\Onl)$ be closed linear subspaces containing the constants. Write $U_c=U\cap H^1_c$, $W_c=W\cap L^2_c$. Define the homogeneous subproblem operators $R:W\to U$ and $S:U\to W$ by
\[
a(Rv,\phi)=c(\phi,v),\qquad b(Su,\psi)=c(u,\psi),
\quad \phi\in U,\ \psi\in W.
\]
Then $R(W_c)\subset U_c$ and $S(U_c)\subset W_c$. On these normalized spaces the full iteration operators $RS$ and $SR$ are positive self-adjoint in the $a$ and $b$ inner products, respectively, and have norms at most $q^2$. Furthermore, for the homogeneous alternating iteration $v_{n+1}=Su_n$, $u_{n+1}=Rv_{n+1}$ with $u_0\in U_c$,
\begin{equation}\label{eq:unified-energy-rate}
\|(u_{n+1},v_{n+1})\|_{X_0}\le q^2\|(u_n,v_n)\|_{X_0},\qquad n\ge1.
\end{equation}
The constant $q$ is independent of $U$ and $W$.
\end{proposition}
\begin{proof}
The operators exist by coercivity of $a$ and $b$ on the closed subspaces. Testing with constants shows that $R$ and $S$ preserve the weighted integrals, hence map the indicated normalized spaces into each other. Testing instead with $Rv$ and $Su$ and using \eqref{eq:strengthened-CS} gives
\[
\|Rv\|_a\le q\|v\|_b,\qquad \|Su\|_b\le q\|u\|_a,
\quad v\in W_c,\ u\in U_c.
\]
The defining identities show that $R$ and $S$ are adjoint in these inner products, since $a(Rv,u)=c(u,v)=b(v,Su)$. Thus $RS$ and $K:=SR$ are positive self-adjoint, with norms bounded by $q^2$.

For $n\ge1$, $u_n=Rv_n$ and $v_{n+1}=Kv_n$. By \eqref{eq:energy-blocks} and the definition of $R$,
\[
2\|(Rv,v)\|_{X_0}^2=b(v,v)-a(Rv,Rv)=b((I-K)v,v),\qquad v\in W_c.
\]
The positive operator $I-K$ has a bounded positive square root commuting with $K$. Therefore
\begin{align*}
2\|(u_{n+1},v_{n+1})\|_{X_0}^2
&=\|(I-K)^{1/2}Kv_n\|_b^2\\
&\le q^4\|(I-K)^{1/2}v_n\|_b^2
=2q^4\|(u_n,v_n)\|_{X_0}^2.
\end{align*}
This proves \eqref{eq:unified-energy-rate}.
\end{proof}

\begin{remark}
The connection with the alternating projection method of \cite{Lions} can be seen directly. In $U_c\times W_c$ with the energy inner product \eqref{eq:p.i}, the maps $(u,v)\mapsto(Rv,v)$ and $(u,v)\mapsto(u,Su)$ are the orthogonal projections onto their respective graphs. Indeed, the defining variational identities show that the difference between a pair and its image is orthogonal to the corresponding graph. Thus the iteration is a composition of orthogonal projections, but the proof above requires neither a direct-sum decomposition nor compactness of the iteration operator.
\end{remark}

 \begin{theorem} \label{th:conv_cont}
Let $f \in L^2 (\Omega_\ell)$ and $g\in L^2(\Onl)$ satisfy the global compatibility condition, let $(u,v)\in X_0$ be the weak solution of the coupled system \eqref{problema local}--\eqref{problema no local}, and let $u_0\in H^1_c$. Then the alternating method $(M)$ converges to $(u,v)$. That is
$$
u_n \to u \qquad \mbox{in } H^1 (\Omega_\ell),
$$
$$
v_n \to v \qquad \mbox{ in } L^2 (\Omega_{n\ell}).
$$
Moreover, the convergence is geometric: there exists $\theta\in[0,1)$, depending only on $\Ol$, $\Onl$, $J$ and $G$, such that
$$
\|(u_{n+1}-u,v_{n+1}-v)\|_{X_0}\le \theta\, \|(u_{n}-u,v_{n}-v)\|_{X_0}\qquad \mbox{for every } n\ge 1,
$$
and hence
$$
\|u_n - u\|_{H^1(\Ol)}+\|v_n - v\|_{L^2(\Omega_{n\ell})}\le C \theta^{n-1} ,
$$
with $C$ depending on $\|(u_1-u,v_1-v)\|_{X_0}$.
\end{theorem}

\begin{proof}
By Remark \ref{rem:f=0} it suffices to consider the homogeneous iteration. Apply Proposition \ref{prop:unified-convergence} with $U=H^1(\Ol)$, $W=L^2(\Onl)$, $R=L_\ell$ and $S=L_{n\ell}$. Estimate \eqref{eq:unified-energy-rate} gives the assertion with $\theta=q^2$, and the convergence in the product norm follows from Lemma \ref{lemma:equivH}.
\end{proof}

\section{ Numerical Approximations}

\label{sect-numerical}
The framework established in the continuous setting translates directly to the discrete level. Let
$$\U\subset H^1(\Omega_\ell),\qquad \V\subset L^2(\Omega_{n\ell})$$
be finite dimensional conforming approximation spaces, both containing the constants (assumption $(H_D)$). Set
$$\U_c=\U\cap H^1_c,\qquad X_{0,D}=\U_c\times\V.$$
The discrete coupled problem consists in minimizing $E$ on $X_{0,D}$. By the continuous coercivity estimate it has a unique minimizer $(u_D,v_D)$. As in the continuous case, compatibility and the inclusion of the constants allow us to test its variational equations with arbitrary functions of $\U\times\V$. In particular, the stability constants are independent of the approximation spaces.

For a given $v_D\in\V$ let $L^f_{\ell,D}(v_D)=u_D\in\U$ be the unique solution of
\begin{equation}\label{eq:discrete-local}
\int_{\Ol}\nabla u_D\cdot\nabla\bar u_D\,dx
+\int_{\Ol}\!\int_{\Onl}J(x-y)\big(u_D(x)-v_D(y)\big)\bar u_D(x)\,dy\,dx
=\int_{\Ol}f\,\bar u_D\,dx
\end{equation}
for every $\bar u_D\in\U$, and for a given $u_D\in\U$ let
$L^g_{n\ell,D}(u_D)=v_D\in\V$ be the unique solution of
\begin{equation}\label{eq:discrete-nonlocal}
\begin{aligned}
&\int_{\Onl}\!\int_{\Onl}G(x-y)\big(v_D(x)-v_D(y)\big)\bar v_D(x)\,dy\,dx\\
&\qquad+\int_{\Onl}\!\int_{\Ol}J(x-y)\big(v_D(x)-u_D(y)\big)\bar v_D(x)\,dy\,dx
=\int_{\Onl}g\,\bar v_D\,dx
\end{aligned}
\end{equation}
for every $\bar v_D\in\V$. Both operators are well defined and satisfy the
bounds of Lemmas \ref{lema.est.u} and \ref{lema.est.v} with the same
constants, since Corollary \ref{cor:Poincare-l} and Lemma
\ref{lem:Poincare-nl} hold for every function of $H^1(\Ol)$ and $L^2(\Onl)$, in
particular for discrete ones. As in the continuous case they are affine,
$L^f_{\ell,D}(v_1)-L^f_{\ell,D}(v_2)=L_{\ell,D}(v_1-v_2)$ with $L_{\ell,D}$
linear, and by $(H_D)$ they fix the constants: $L_{\ell,D}(\mathbf 1)=\mathbf 1$
and $L_{n\ell,D}(\mathbf 1)=\mathbf 1$.

Testing \eqref{eq:discrete-local} with $\bar u_D\equiv\mathbf 1$ and
\eqref{eq:discrete-nonlocal} with $\bar v_D\equiv\mathbf 1$ (legitimate by
$(H_D)$) gives the discrete analogues of
\eqref{eq:compat-loc}--\eqref{eq:compat-nloc},
\begin{equation}\label{eq:discrete-compat}
\int_{\Ol}\Jnl\,L^f_{\ell,D}(v_D)=\int_{\Onl}\Jl\,v_D+\int_{\Ol}f,
\qquad
\int_{\Onl}\Jl\,L^g_{n\ell,D}(u_D)=\int_{\Ol}\Jnl\,u_D+\int_{\Onl}g .
\end{equation}

The discrete alternating method is: given $u_{D,0}\in\U_c$,
\begin{equation}\label{eq:MD}
(M_D)\quad
\begin{cases}
v_{D,n+1}&=L^g_{n\ell,D}(u_{D,n}),\\[2pt]
u_{D,n+1}&=L^f_{\ell,D}(v_{D,n+1}).
\end{cases}
\end{equation}

By \eqref{eq:discrete-compat} and global compatibility, $u_{D,0}\in\U_c$ implies $u_{D,n}\in\U_c$ for all $n$. Subtracting the discrete coupled solution, the errors satisfy the homogeneous alternating iteration, with both components of the error having zero weighted mean for $n\ge1$. Proposition \ref{prop:unified-convergence}, applied with $U=\U$, $W=\V$, $R=L_{\ell,D}$ and $S=L_{n\ell,D}$, gives
\[
\|(u_{D,n+1}-u_D,v_{D,n+1}-v_D)\|_{X_0}
\le q^2\|(u_{D,n}-u_D,v_{D,n}-v_D)\|_{X_0},\qquad n\ge1.
\]
In particular, the local iteration operator restricted to $\U_c$ has spectral radius at most $q^2<1$. The rate is uniform with respect to the conforming spaces for fixed domains and kernels, but need not be uniform in the interaction radius.

The preceding argument also gives a variational characterization of the convergence factor, which allows us to compare the discrete and continuous iterations.
\begin{proposition}\label{prop:spectral-convergence}
For fixed domains and kernels, let $\rho(U,W)$ denote the spectral radius of $RS$ restricted to $U_c$, with the notation of Proposition \ref{prop:unified-convergence}. Then
\begin{equation}\label{eq:rho-variational}
\rho(U,W)=
\sup_{\substack{u\in U_c,\ u\ne0\\v\in W_c,\ v\ne0}}
\frac{|c(u,v)|^2}{a(u,u)b(v,v)}.
\end{equation}
Here the right-hand side is understood to be zero if either normalized space is trivial. In particular, setting
\[
\rho_{\mathrm{cont}}=\rho(H^1(\Ol),L^2(\Onl)),\qquad
\rho_D=\rho(\U,\V),
\]
we have
\begin{equation}\label{eq:rho-comparison}
0\le\rho_D\le\rho_{\mathrm{cont}}\le q^2<1.
\end{equation}
Moreover, $\rho_D$ is nondecreasing along nested conforming approximation spaces. If the spaces $\U_h$ and $\V_h$ contain the constants and approximate every function of $H^1(\Ol)$ and $L^2(\Onl)$, respectively, in the corresponding norms as $h\to0$, then
\begin{equation}\label{eq:rho-limit}
\lim_{h\to0}\rho(\U_h,\V_h)=\rho_{\mathrm{cont}}.
\end{equation}
\end{proposition}
\begin{proof}
On the normalized spaces $R=S^*$, where the adjoint is taken with respect to $a$ and $b$. Since $RS=S^*S$ is positive self-adjoint, its spectral radius is its operator norm, namely $\|S\|_{a\to b}^2$. The identity
\[
\|Su\|_b=\sup_{v\in W_c,\ v\ne0}\frac{|c(u,v)|}{\|v\|_b}
\]
then gives \eqref{eq:rho-variational} in the nontrivial case. The comparison \eqref{eq:rho-comparison} and monotonicity for nested spaces follow from the inclusions of the sets over which the supremum is taken.

For the limit, let $u\in H^1_c$ and $v\in L^2_c$ be nonzero. By the approximation assumptions, choose $\widetilde u_h\in\U_h$ and $\widetilde v_h\in\V_h$ converging to $u$ and $v$ in the respective norms. Subtract their weighted means to obtain
\[
u_h=\widetilde u_h-\frac{\int_{\Ol}\Jnl\widetilde u_h}{\int_{\Ol}\Jnl},\qquad
v_h=\widetilde v_h-\frac{\int_{\Onl}\Jl\widetilde v_h}{\int_{\Onl}\Jl}.
\]
The constants belong to both approximation spaces, and the two weighted mean functionals are continuous. Hence $u_h\in\U_h\cap H^1_c$ and $v_h\in\V_h\cap L^2_c$ still converge to $u$ and $v$. By continuity of the forms and positivity of the denominators,
\[
\liminf_{h\to0}\rho(\U_h,\V_h)\ge
\frac{|c(u,v)|^2}{a(u,u)b(v,v)}.
\]
Taking the supremum over $u$ and $v$ and using \eqref{eq:rho-comparison} gives \eqref{eq:rho-limit}. No nestedness assumption is needed for this limit.
\end{proof}
\begin{remark}
Notice that the previous proposition concerns the exact Galerkin forms.  Numerical quadrature may affect the monotonicity of the computed spectral radii.
    
\end{remark}

For the implementation, let $\{\varphi_i\}$ and $\{\chi_k\}$ be bases of $\U$ and $\V$, respectively. Define
$$
\begin{array}{ll}
A_{ij}=\displaystyle\int_{\Ol}\nabla\varphi_i\cdot\nabla\varphi_j,&(M_J)_{ij}=\displaystyle\int_{\Ol}\Jnl\varphi_i\varphi_j,\\[8pt]
C_{ik}=\displaystyle\int_{\Ol}\int_{\Onl}J(x-y)\varphi_i(x)\chi_k(y)\,dy\,dx,&(N_J)_{kl}=\displaystyle\int_{\Onl}\Jl\chi_k\chi_l,\\[8pt]
\multicolumn{2}{l}{(S_G)_{kl}=\displaystyle\frac12\int_{\Onl}\int_{\Onl}G(x-y)(\chi_k(x)-\chi_k(y))(\chi_l(x)-\chi_l(y))\,dy\,dx.}
\end{array}
$$
The discrete system is then given by
$$\begin{pmatrix}A+M_J&-C\\-C^\top&S_G+N_J\end{pmatrix}\binom{U}{V}=\binom{\mathbf f}{\mathbf g},$$
where $\mathbf f_i=\int_{\Ol}f\varphi_i$ and $\mathbf g_k=\int_{\Onl}g\chi_k$. The alternating method is a block Gauss--Seidel iteration, with iteration matrix
$$T_D=(A+M_J)^{-1}C(S_G+N_J)^{-1}C^\top.$$
For bases forming partitions of unity we have $M_J\mathbf1=C\mathbf1$, $N_J\mathbf1=C^\top\mathbf1$, and $S_G\mathbf1=0$. Thus $T_D\mathbf1=\mathbf1$. Its restriction to $\U_c$ has spectral radius less than one. To preserve these identities in practice, the coupling matrices must be assembled using consistent quadrature rules.

For bounded kernels with compact support, only pairs of elements within the horizon need to be considered. The integrations are over the two physical domains; no exterior mesh is required for the present Neumann problem. If the kernels are discontinuous at the horizon, some care is needed in handling the numerical integration.

\section{ Numerical Examples}\label{sect-examples}

We consider uniform meshes of size $h=1/n$ and kernels of interaction radius $\varepsilon$.  We denote by ${\rho=\rho(h,\varepsilon)}$ the spectral radius of $T_D$, restricted to $\U_c$  (i.e. $\rho=\lambda_2(T_D)$ when the eigenvalues are ordered nonincreasingly and the normalized local space is nontrivial; the largest eigenvalue, $\lambda_1=1$, corresponds to constants. Indeed, writing $A_*=A+M_J$ and $B_*=S_G+N_J$, the matrix $T_D$ is similar to the symmetric positive semidefinite matrix $A_*^{-1/2}CB_*^{-1}C^\top A_*^{-1/2}$).

By Propositions \ref{prop:unified-convergence} and \ref{prop:spectral-convergence}, for each fixed choice of kernels we have
\[
\rho(h,\varepsilon)\le\rho_{\mathrm{cont}}(\varepsilon)\le q(\varepsilon)^2<1,
\]
independently of $h$. Moreover, for approximating conforming spaces the exact Galerkin spectral radius converges to $\rho_{\mathrm{cont}}(\varepsilon)$ as $h\to0$. The numerical experiments below investigate the actual values of $\rho$, their sensitivity to mesh refinement, and their dependence on the interaction radius and the scaling of the kernels. In particular, we explore whether the convergence remains fast as the interaction radius decreases, a question not covered by the preceding theory.

\subsection{The one-dimensional case}
We take $\Ol=(0,1)$, $\Onl=(-1,0)$, $f=1$, $g=-1$, and triangular shaped kernels
$$J=G=k_\varepsilon,\qquad k_\varepsilon(z)=\frac1\varepsilon\left(1-\frac{|z|}{\varepsilon}\right)_+.$$
We use continuous piecewise linear elements ($P_1$) in $\Ol$ and either $P_1$ or piecewise constant elements ($P_0$) in $\Onl$. The integrals are evaluated by splitting the quadrature at the breakpoints of the kernel.

\begin{figure}[htbp]
\centering
\includegraphics[width=.47\linewidth]{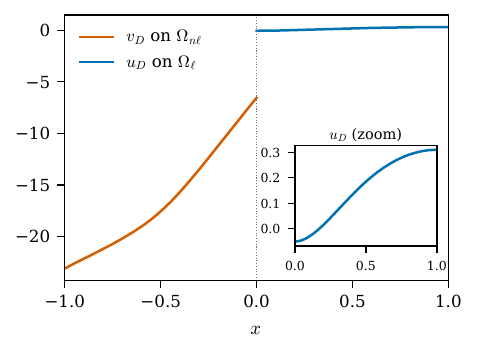}\hfill
\includegraphics[width=.47\linewidth]{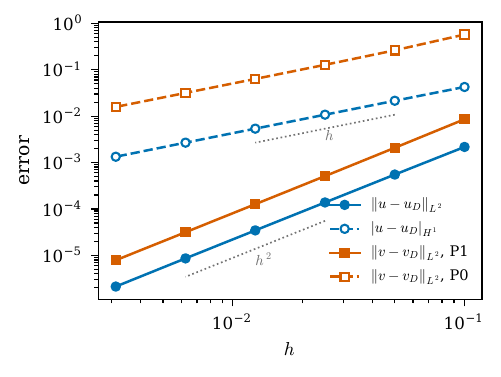}
\caption{ One-dimensional solution and convergence under mesh refinement ($\varepsilon=0.6$).}
\label{fig:num1h}
\end{figure}

For $\varepsilon=0.6$, Figure \ref{fig:num1h} shows the solution ($n=160$, $P_1/P_1$) and the errors with respect to a $P_1/P_1$ reference solution on a mesh with $n=2560$. We observe order two in $L^2$ for $P_1$ and order one for $P_0$, as well as order one in the local $H^1$ seminorm.

\begin{figure}[htbp]
\centering
\includegraphics[width=.5\linewidth]{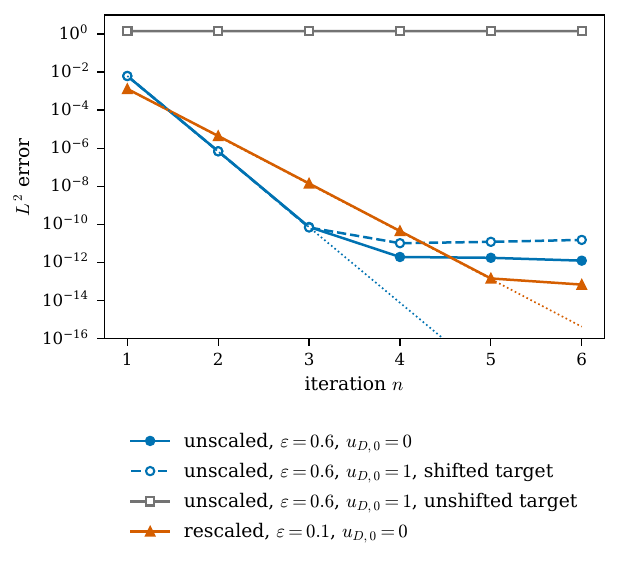}
\caption{ Decay of the $L^2$ error along the alternating method in one dimension. 
For the unscaled kernel $J=G=k_\varepsilon$ with $\varepsilon=0.6$, the iteration started from 
$u_{D,0}=0$ converges to the normalized discrete solution $(u_D,v_D)$. If it is started from 
$u_{D,0}=1$, then it converges instead to the shifted solution $(u_D+1,v_D+1)$, in agreement 
with the conservation property. The curve labelled “unshifted target” corresponds to the same run, 
but with the error measured against $(u_D,v_D)$; it therefore does not converge to zero. 
The fourth curve corresponds to the rescaled kernel 
$J=G=12\varepsilon^{-2}k_\varepsilon$ with $\varepsilon=0.1$. 
The dotted lines indicate the geometric decay predicted by the convergence factor $\rho$.}
\label{fig:num1it}
\end{figure}

Figure \ref{fig:num1it} illustrates the convergence of $(M_D)$ to the discrete solution. For $u_{D,0}=0$ the iteration converges to the normalized solution, whereas for $u_{D,0}=1$ it converges to $(u_D+1,v_D+1)$, in agreement with the conservation property. For the unscaled kernel with $\varepsilon=0.6$ and $n=160$ we have $\rho\simeq 1.07\cdot10^{-4}$.

\subsection{Rescaling the kernels}
Although no rescaling is required in the preceding analysis, it is of interest when the interaction radius tends to zero. Indeed, for the kernel with  mass equal to one  used here, the second moment is of order $\varepsilon^2$. Thus the nonlocal diffusion vanishes on smooth functions away from the boundary unless the kernel is rescaled. More precisely, setting $G_\varepsilon=a_d\varepsilon^{-2}k_\varepsilon$, with $a_d$ chosen so that
$$\frac12\int_{\RR^d}G_\varepsilon(z)z_i z_j\,dz=\delta_{ij},$$
the nonlocal diffusion operator converges formally to $-\Delta$ in the interior. We take $J_\varepsilon=G_\varepsilon$ also, since rescaling only $G$ would leave the interaction between the two domains vanishing: for the present  interface the integral of $k_\varepsilon(x-y)$ over $\Ol\times\Onl$ is of order $\varepsilon$, whereas that of the rescaled kernel is of order $\varepsilon^{-1}$. The latter penalizes jumps across the interface. This motivates comparison with the Neumann problem on the whole domain.

\begin{figure}[htbp]
\centering
\includegraphics[width=.47\linewidth]{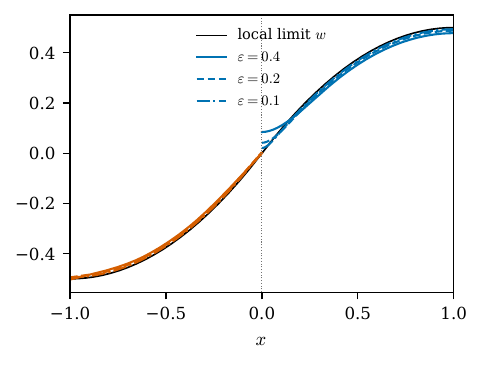}\hfill
\includegraphics[width=.47\linewidth]{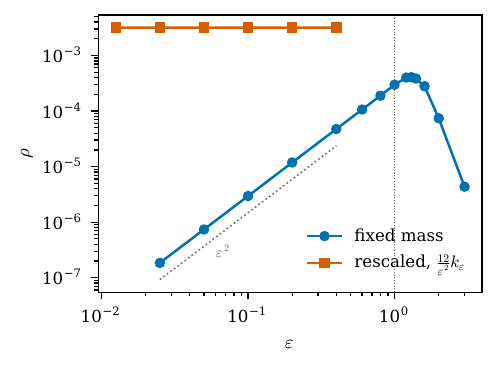}
\caption{ Comparison with the local solution and dependence of $\rho$ on the interaction radius in one dimension.  The rescaled triangular kernel uses $a_1=12$; the fixed mass curve uses no rescaling. }
\label{fig:num1res}
\end{figure}

For our triangular kernel, $a_1=12$,  Figure \ref{fig:num1res} shows that, after subtracting the common mean, the computed solutions approach the local Neumann solution $w(x)=x-x|x|/2$. The same figure shows that $\rho$ behaves approximately as $\varepsilon^2$ for small radii with fixed mass, but remains nearly constant over the tested range when both kernels are rescaled.

\subsection{The two-dimensional case}
We take $\Ol=(0,1)^2$, $\Onl=(-1,0)\times(0,1)$ and
$$k_\varepsilon(z)=\frac{\mathbf1_{B_\varepsilon(0)}(z)}{\pi\varepsilon^2}.$$
We use $P_1$ in $\Ol$ and $P_0$ in $\Onl$ on uniform triangular meshes. The interaction integrals are computed using disk--triangle intersection areas and adaptive quadrature. We consider two sets of data: $(f,g)=(1,-1)$ and $(f,g)=(2x_2,-2(1-x_2))$.

\begin{figure}[htbp]
\centering
\includegraphics[width=.95\linewidth]{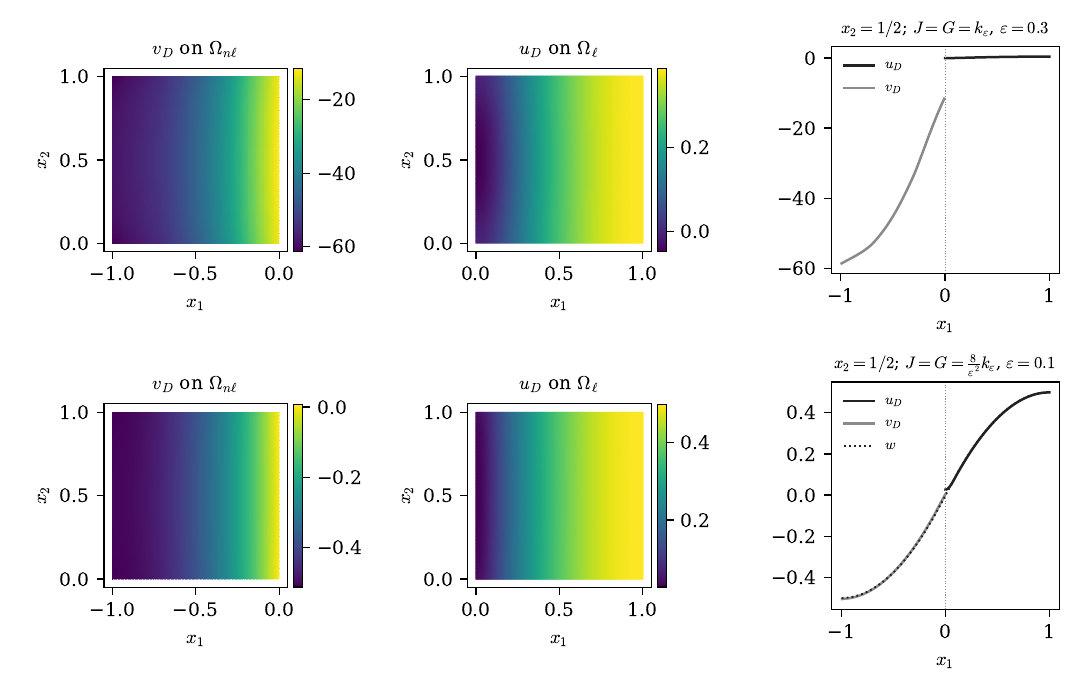}
\caption{ Two-dimensional solutions with fixed mass (top) and rescaled kernels (bottom), for $(f,g)=(1,-1)$.}
\label{fig:num2sol}
\end{figure}

Figure \ref{fig:num2sol} shows the solutions for the first set of data, with $J=G=k_\varepsilon$ and with $J=G=8\varepsilon^{-2}k_\varepsilon$ (here $a_2=8$). In the latter case the solution, shifted to have zero mean, is close to $w(x_1,x_2)=x_1-x_1|x_1|/2$.

\begin{figure}[htbp]
\centering
\includegraphics[width=.55\linewidth]{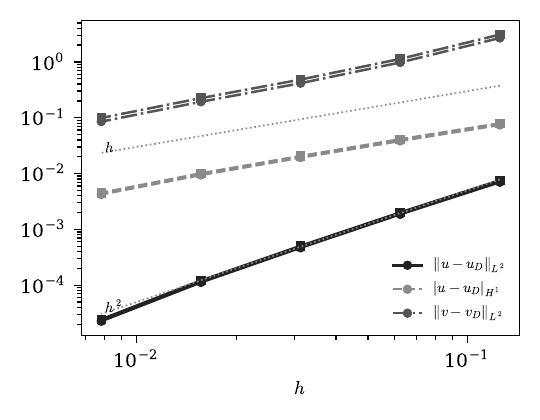}
\caption{ Errors under mesh refinement in two dimensions (circles: first data set; squares: second data set).}
\label{fig:num2h}
\end{figure}

\begin{figure}[htbp]
\centering
\includegraphics[width=.95\linewidth]{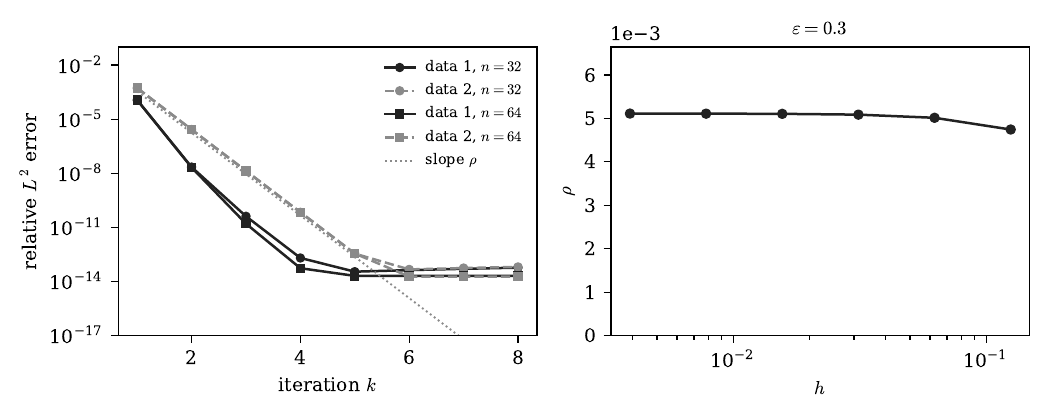}
\caption{ Relative iteration errors and dependence of $\rho$ on $h$ in two dimensions. Left: geometric decay for the two data sets and two mesh sizes. Right: spectral radius for $\varepsilon=0.3$ under mesh refinement, illustrating its weak dependence on $h$.}
\label{fig:num2it}
\end{figure}

For $J=G=k_{0.3}$, Figures \ref{fig:num2h} and \ref{fig:num2it} show the discretization errors (using $n=256$ as reference) and the convergence of the alternating method. For both sets of data we observe orders two and one for $u$ in $L^2$ and $H^1$, respectively, and approximately order one for $v$ in $L^2$.  The behavior of $\rho$ under mesh refinement is consistent with Proposition \ref{prop:spectral-convergence}: the right panel of Figure \ref{fig:num2it} shows a slight increase in $\rho$ as $h$ decreases, with values approaching a nearly constant level. This agrees with the convergence of the exact Galerkin spectral radius to its continuous counterpart (and its monotonicity for nested spaces). Moreover, the actual values are remarkably insensitive to $h$ over the tested range.

\begin{figure}[htbp]
\centering
\includegraphics[width=.55\linewidth]{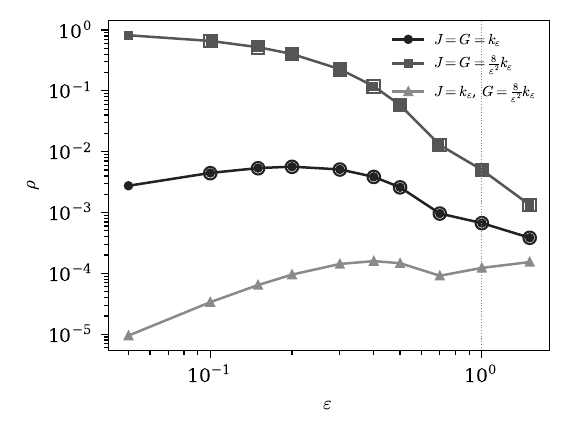}
\caption{ Dependence of $\rho$ on $\varepsilon$ for different scalings (filled markers: $n=64$; open markers: $n=32$).}
\label{fig:num2rho}
\end{figure}

\begin{figure}[htbp]
\centering
\includegraphics[width=.55\linewidth]{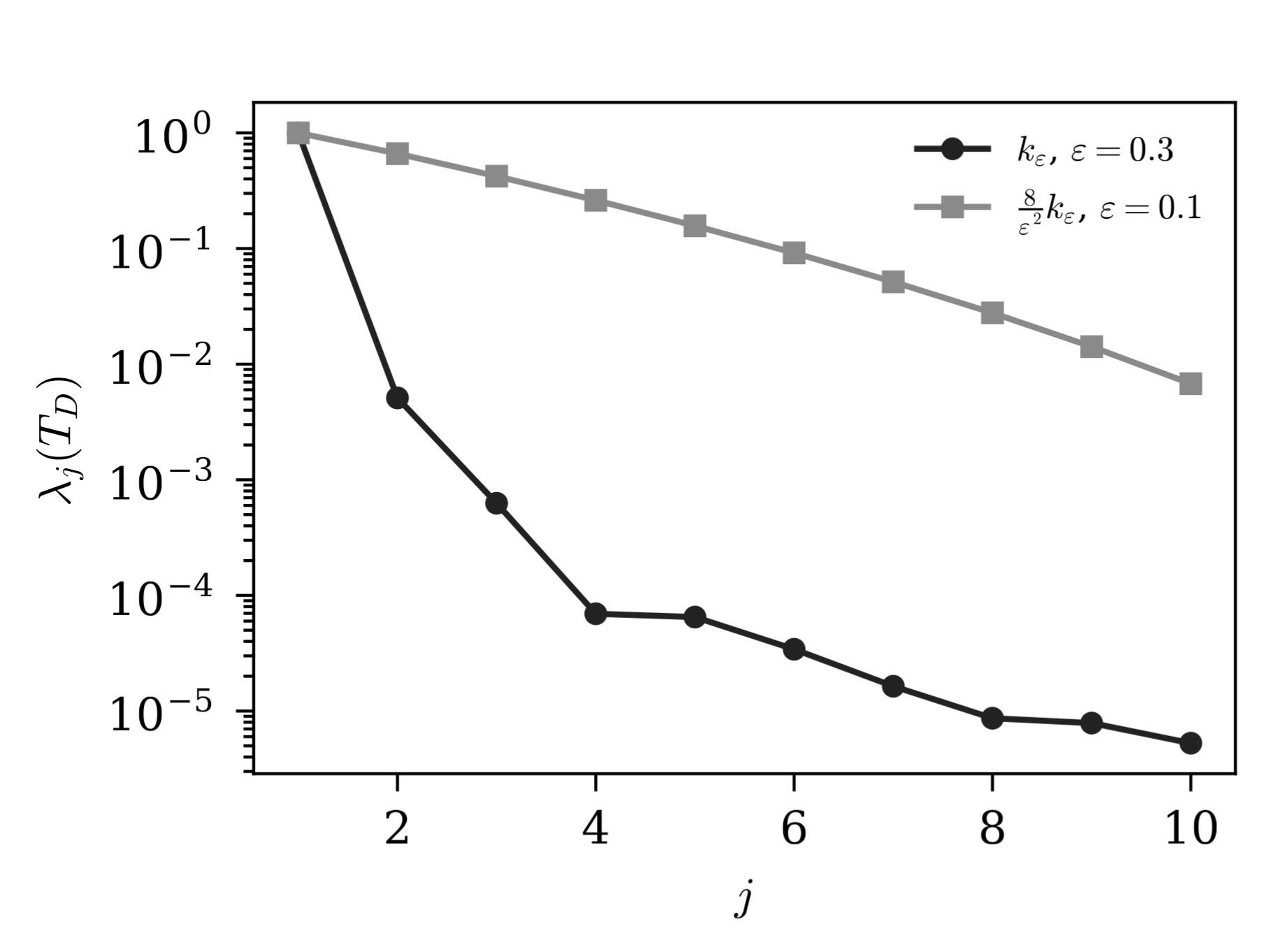}
\caption{ 
First ten eigenvalues of $T_D$.
}
\label{fig:num2spec}
\end{figure}

Finally, Figure \ref{fig:num2rho} compares the iteration rates for three scalings. In contrast to the one-dimensional experiment, rescaling both kernels leads to values of $\rho$ close to one for small $\varepsilon$.   Rescaling only $G$ gives much smaller values, but corresponds to a different coupling. Figure \ref{fig:num2spec}, in turn,  shows the first ten eigenvalues of $T_D$ in both, fixed mass and rescaled  cases (2D case).

 
These experiments highlight the distinction between mesh independent convergence, established theoretically for fixed kernels, and robustness with respect to the interaction radius. While the former holds for all the scalings considered here, the results for the two dimensional problem with both kernels rescaled suggest a deterioration of the convergence rate as $\varepsilon$ decreases. 

\clearpage

\section{Acknowledgments}
During the preparation of this work, the authors used ChatGPT to improve the presentation and reorganize the content, to implement and run the numerical experiments under the authors' direction, and to explore proof strategies—specifically, identifying  alternative shorter proofs. After using this tool, the authors thoroughly verified, reviewed, and edited all mathematical arguments, code, and text as needed, and take full responsibility for the proofs, results, and claims in the published article.

\bibliographystyle{plain}

\end{document}